\documentclass[11pt,reqno]{amsart}
\usepackage[T1]{fontenc}
\usepackage{lmodern,amsmath,amssymb,mathtools,microtype,tikz-cd}
\usepackage[a4paper,textwidth=158mm,textheight=242mm,headheight=14pt,headsep=7mm,centering]{geometry}
\usepackage[shortlabels]{enumitem}
\usepackage[mathscr]{eucal}
\usepackage{xcolor}
\usepackage[normalem]{ulem}
\definecolor{navy}{HTML}{163D63}
\definecolor{greenlink}{HTML}{006764}
\usepackage[colorlinks,linkcolor=navy,citecolor=greenlink,urlcolor=greenlink,bookmarksnumbered=true,pdfencoding=auto]{hyperref}
\usepackage{bookmark}
\hypersetup{pdftitle={Cyclic covers, perverse sheaves and the decomposition theorem},
 pdfsubject={Semisimplicity and relative hard Lefschetz}}
\newtheorem{mainthm}{Theorem}

\newtheorem{thm}{Theorem}[section]
\newtheorem{prop}[thm]{Proposition}
\newtheorem{lem}[thm]{Lemma}

\theoremstyle{definition}
\newtheorem{defn}[thm]{Definition}
\theoremstyle{remark}
\newtheorem{rem}[thm]{Remark}
\numberwithin{equation}{section}
\setlist[enumerate]{label=\textup{(\roman*)},leftmargin=2.3em,itemsep=2pt,topsep=4pt}
\allowdisplaybreaks[1]
\newcommand{\A}{\mathbb A}
\newcommand{\G}{\mathbb G_m}
\newcommand{\PP}{\mathbb P}
\newcommand{\Q}{\mathbb Q}
\newcommand{\C}{\mathbb C}
\newcommand{\F}{\mathbb F}
\newcommand{\Lam}{\Lambda}
\newcommand{\Ql}{\overline{\Q}_{\ell}}
\newcommand{\cS}{\mathcal S}
\newcommand{\cA}{\mathcal A}
\newcommand{\cL}{\mathcal L}
\newcommand{\cE}{\mathcal E}
\newcommand{\cR}{\mathcal R}
\newcommand{\cT}{\mathcal T}
\newcommand{\cH}{\mathcal H}

\newcommand{\cO}{\mathcal O}

\newcommand{\pH}{{}^{p}\!\cH}
\newcommand{\DD}{\mathbb D}
\newcommand{\Vt}{V^\times}
\newcommand{\Db}{D^b_c}
\newcommand{\phiu}{\Phi_U}
\newcommand{\ip}{j_{!*}}
\DeclareMathOperator{\Tot}{Tot}

\newcommand{\im}{\operatorname{im}}
\DeclareMathOperator{\Perv}{Perv}
\DeclareMathOperator{\Loc}{Loc}
\DeclareMathOperator{\Hom}{Hom}
\DeclareMathOperator{\Ext}{Ext}
\DeclareMathOperator{\supp}{supp}
\DeclareMathOperator{\rk}{rk}
\newcommand{\arxiv}[1]{\mbox{\href{https://arxiv.org/abs/#1}{arXiv:#1}}}
\title[Cyclic covers and perverse sheaves]{Cyclic covers, perverse sheaves and the decomposition theorem}
\author{Xueqing Wen}
\address{Chongqing University of Technology, No. 69, Hongguang Avenue, Banan District, Chongqing, 400054, China.}
\email{wenxq@cqut.edu.cn}
\date{}
\begin{document}
\begin{abstract}
For any finite collection of perverse sheaves on a projective variety, we construct an exact, fully faithful functor from the Serre subcategory generated by them to the category of local systems on a dense open subset of a parameter space of cyclic covers. Moreover, this functor preserves simple objects.

Using this functor, we give new proofs of the decomposition theorem and relative hard Lefschetz over \(\C\) for semisimple perverse sheaves of geometric origin. Over finite fields, we give a new proof that proper pushforwards of pure complexes have geometrically semisimple perverse cohomology. For projective morphisms and pure perverse sheaves, we also give new proofs of relative hard Lefschetz and the decomposition theorem over the algebraic closure. In both settings, the key step is to reduce semisimplicity for perverse sheaves to Deligne's semisimplicity theorems for local systems.
\end{abstract}
\maketitle

\section{Introduction}\label{intro}

\subsection{Main theorem}

Let $k$ be an algebraically closed field and let $Y$ be a projective variety over $k$. All varieties are assumed to be separated and of finite type. In this paper, we will consider perverse sheaves with respect to the middle perversity in either of the following cases:
\begin{itemize}[nosep]
    \item \emph{Betti.} We take $k=\C$ and consider algebraically constructible sheaves with coefficients in a field $\Lam$.
    \item \emph{\'Etale.} We consider constructible \'etale sheaves with coefficients in $\Lam =\Ql$, where $\ell$ is invertible in $k$.
\end{itemize}
We use $\Db(Y,\Lam)$ to denote the bounded derived category of constructible sheaves and use $\Perv(Y, \Lam)$ to denote the category of perverse sheaves with coefficients $\Lam$ on $Y$. Tate twists are understood to be trivial in the Betti setting.

Let $L$ be a very ample line bundle on $Y$ and $m$ be a positive integer. We consider a  linear system $V\subseteq H^0(Y,L^m)$ on $Y$ which defines a closed immersion $\iota_V\colon Y\hookrightarrow\PP(V^\vee)$, and denote $N=\dim V$ and $\Vt=V\setminus\{0\}$. 

Choose an integer $n>1$ with $n\mid m$ so that it is invertible in both $k$ and $\Lam$, and we fix a nontrivial character $\chi: \mu_n(k)\to \Lam^\times$. For any $s\in \Vt$, let $D_s$ be the zero locus of $s$ and $\cL_{s}^\chi$ be the $\chi$-isotypic summand of the pushforward of $\Lam$ on $Y\setminus D_s$ along the cyclic cover $z^n=s$ with the action of $\mu_n(k)$. Throughout, the subscript $\chi$ on a complex with $\mu_n(k)$-action denotes the $\chi$ isotypic component.

For a finite set $\cS\subset \Perv(Y, \Lam)$, we use $\cA_{\cS}$ to denote the Serre subcategory generated by $\cS$. We use $\Loc(Y, \Lam)$ to denote the category of finite rank local systems in the Betti setting, or lisse $\Ql$-sheaves in the \'etale setting.

\begin{mainthm}\label{main}
Assume that \(m\ge 3\). For every finite set \(\cS\subset \Perv(Y, \Lam)\), there is an open dense subset \(U\subset\Vt\) and an exact, fully faithful functor
\begin{equation}\label{Phi}
 \phiu:\cA_{\cS}\longrightarrow\Loc(U,\Lam),\qquad \phiu(P)_s=H^0_c(Y\setminus D_s,P\otimes\cL_s^\chi).
\end{equation}
This functor preserves simple objects, and its essential image is closed under subquotients. Moreover, for \(P\in\cA_{\cS}\) and \(s\in U\), \(H^i_c(Y\setminus D_s,P\otimes\cL_s^\chi)=0\) for \(i\ne 0\).
\end{mainthm}

Actually, for $m\geq 1$ divisible by $n$, we construct a functor $\cT_V: \Perv(Y,\Lam) \to \Perv(\Vt, \Lam)$ from which we can reconstruct $P$ up to isomorphism. When $m\geq 3$ and $P\in\cA_{\cS}$, the local system $\phiu(P)$ on $U$ already determines $P$. Twisting by $\cL_s^\chi$ is essential here.

We assume that $m\geq 3$ to ensure that for any nonzero $P\in\Perv(Y,\Lam)$, $\cT_V(P)$ has full support; restricting to a common dense open subset on which $\{\cT_V(P)\mid P\in \cS\}$ are all shifted local systems gives the functor $\Phi_U$. When $\dim Y>0$, no single open subset $U$ works for all perverse sheaves in $\Perv(Y, \Lam)$.

Theorem~\ref{main} enables us to reduce properties of finitely many perverse sheaves on a projective variety to properties of local systems on another variety. As we will see, it gives some unexpected applications.

\subsection{Semisimplicity and hard Lefschetz}

For \(\Lam=\Q\) or \(\C\), recall that simple perverse sheaves of \emph{geometric origin} are obtained from the constant sheaf on a point by iterating the operations of \cite[6.2.4]{BBD} and passing to simple perverse constituents; a complex is of geometric origin if all of its simple perverse constituents are. As applications of Theorem~\ref{main}, we obtain new proofs of the following two theorems of Beilinson, Bernstein, Deligne, and Gabber \cite{BBD}.

\begin{mainthm}\label{appl}
Let \(f:X\to S\) be a proper morphism of complex varieties, and let \(P\) be a semisimple perverse sheaf of geometric origin with coefficients in \(\Lam=\Q\) or \(\C\) on $X$. Then \(Rf_*P\) is a semisimple complex of geometric origin. Moreover, if \(f\) is projective and \(\eta=c_1(M)\) for an \(f\)-ample line bundle \(M\), then
\begin{equation}\label{rhl}
   \eta^r:\pH^{-r} Rf_*P \xrightarrow{\ \sim\ }\pH^{r}Rf_*P \qquad(r\ge 0).
\end{equation}
\end{mainthm}

\begin{mainthm}\label{pure}
Let \(f_0:X_0\to S_0\) be a proper morphism of varieties over \(\F_q\), and let \(K_0\) be a pure constructible \(\Ql\)-complex, where \(\ell\nmid q\). Then \(\pH^i Rf_{0*}K_0\) is geometrically semisimple for every $i$. 

Moreover, if \(f_0\) is projective, \(K_0\) is a pure perverse sheaf, and \(\eta=c_1(M_0)\) for an \(f_0\)-ample line bundle \(M_0\), then
\begin{equation}\label{rhlfq}
  \eta^r:\pH^{-r}Rf_{0*}K_0\xrightarrow{\ \sim\ } \pH^rRf_{0*}K_0(r)\qquad(r\ge 0),
\end{equation}
and the base change of \(Rf_{0*}K_0\) to \(\overline{\F}_q\) is a semisimple complex.
\end{mainthm}

In particular, taking \(f_0\) to be the identity map gives the geometric semisimplicity of pure perverse sheaves. Here we do not use Gabber's purity theorem.

The key observation is that Theorem~\ref{main} reduces Theorem~\ref{appl} to smooth projective families, then we can apply Deligne's semisimplicity and Hard Lefschetz theorem for smooth projective families. 

To explain the idea, we consider the case $k=\C$ and $f:X\to S$ is a projective morphism so that $X$ is smooth projective of pure dimension $d$ and $S$ is projective. We fix a very ample line bundle $L$ on $S$. Now take $V=H^0(S, L^4)$ and let $\mathscr{S}_U \to U$ be the universal double cover defined by $z^2=s$ over an open dense subset $U\subset \Vt$. We have the following diagram 
\[
 \begin{tikzcd}[row sep=1.7em, column sep=2.4em]
 \mathscr X_U \ar[r,"f_U"'] \ar[d] \ar[rr,bend left=28,"g"]
   & \mathscr S_U \ar[r,"g_S"'] \ar[d]
   & U \\
 X \ar[r,"f"'] & S,
 \end{tikzcd}
\]
where the left diagram is Cartesian and we choose $U$ so that $g$ is a smooth projective morphism.

As we can see in~\eqref{propertransform}, base change gives the following isomorphism
\begin{equation}\label{key}
 \phiu\bigl(\pH^i Rf_*\Q_X[d]\bigr) \simeq (R^{d+i}g_*\Q)^-,
\end{equation}
which is compatible with cup product with a cohomology class. By Deligne's semisimplicity theorem on the smooth projective family \(g\), we see that $R^{d+i}g_*\Q$, hence $(R^{d+i}g_*\Q)^-$, is semisimple. Then Theorem~\ref{main} asserts that $\pH^i Rf_*\Q_X[d]$ is also semisimple. The hard Lefschetz follows similarly.

Over finite fields, the same universal cyclic cover description controls both weight bounds directly via smooth pullback and proper pushforward, reducing Theorem~\ref{pure} directly to Deligne's theorem for pure lisse sheaves without using Gabber's purity theorem for intermediate extensions.

\subsection{Related work}
The incidence transform in Section~\ref{fouriersec} is closely related to Wang's Fourier transform \cite[Propositions~3.4 and 3.6]{Wang}. For the Fourier--Sato and projective Radon transforms, see \cite{KS,Brylinski,Laumon}, and for recent developments see \cite{LMW,PS}.

Theorems~\ref{appl} and \ref{pure} give new proofs of classical results of Beilinson, Bernstein, Deligne, and Gabber \cite[5.3.8, 5.4.10, 6.2.5, 6.2.10]{BBD}, together with the geometric decomposition of \cite[5.4.5--5.4.6]{BBD} for complexes of the form \(Rf_{0*}K_0\) with \(f_0\) projective and \(K_0\) a pure perverse sheaf. Over \(\C\), independent Hodge-theoretic proofs are due to Saito \cite{SaitoH,SaitoMHM} and to de Cataldo and Migliorini \cite{dCMsemi,dCM}; for the broader theory of arbitrary semisimple coefficients, see \cite{Kashiwara,Drinfeld,Sabbah,Mochizuki,MocWild} and the reductions in \cite{deC}.

In our approach, the only semisimplicity inputs are Deligne's theorems for local systems \cite{HodgeII,WeilII}; in particular, over finite fields our proof of Theorem~\ref{pure} does not use Gabber's purity theorem for intermediate extensions. In Section~\ref{images}, we first treat constant sheaves on smooth varieties and then pass to coefficients of geometric origin by taking direct summands following \cite{Sawin}, while both applications use the universal hyperplane argument of \cite[5.4.11--5.4.15]{BBD} to deduce relative hard Lefschetz in general.

Finally, one should compare Theorem~\ref{main} with Katz's theory of affine twists \cite{KatzACT,KatzMMP}; see also \cite[Theorem~18]{KatzMult} for smooth projective varieties with constant coefficients. For pure objects over finite fields, Katz's higher moment method uses weight arguments to establish generic irreducibility on affine complements. By contrast, under the hypotheses of Section~\ref{intro} with \(m\ge 3\), our approach proves full support for every nonzero perverse sheaf and generic irreducibility for every simple perverse sheaf directly without weights.

\subsection*{Use of generative AI}
While discussing another problem with OpenAI's GPT-6.2 Astra, I came across an early version of the functor $\cT_V$ and realized it could be used to prove the decomposition theorem. I asked Astra for a first draft of the proofs, and from there I substantially reworked the arguments and rewrote the paper. Along the way, I also used ChatGPT and Gemini Neon for help with writing, proofs, and references. I have checked every proof and reference myself and take full responsibility for the entire paper.

\section{The cyclic cover transform}\label{fouriersec}

We use the notations from the Introduction. We will construct an exact, fully faithful functor from perverse sheaves on \(Y\) to perverse sheaves on \(\Vt\) whose stalk at \(s\in\Vt\) computes \(R\Gamma_c(Y\setminus D_s,P\otimes\cL_s^\chi)\) up to a shift. Moreover, this functor preserves simple objects. The construction is a composition of an incidence transform on punctured dual vector spaces with a pullback functor to the punctured affine cone over $Y$.

\subsection{An incidence transform}\label{sec:radon}
Let \(V\) be an \(N\)-dimensional vector space over \(k\) with dual space \(V^\vee\). We denote \(\Vt=V\setminus\{0\}\) and \((V^\vee)^\times=V^\vee\setminus\{0\}\). On the incidence variety and the natural projections,
\[
 Z=\{(v,s)\in(V^\vee)^\times\times\Vt:\langle v,s\rangle=1\},\qquad
 \begin{tikzcd}[row sep=1.4em, column sep=1.2em, baseline=(current bounding box.center)]
 & Z \ar[dl,"a"'] \ar[dr,"b"] \\
 (V^\vee)^\times && \Vt
 \end{tikzcd}
\]
both \(a\) and \(b\) are affine space bundles of rank \(N-1\). We define the \emph{incidence transform} to be
\[
 \cR(G)=Rb_!a^*G[N-1]\qquad\bigl(G\in\Db((V^\vee)^\times,\Lam)\bigr).
\]
Since \((V^\vee)^\vee=V\) canonically, the same formula defines \(\cR\) in the opposite direction from $\Vt$ to $(V^\vee)^\times$, and we write \(\cR^2\) for the composite.

Fix a nontrivial character \(\chi:\mu_n(k)\to\Lam^\times\), and let \(\mathcal K_\chi\) be the \(\chi\)-isotypic summand of \([n]_*\Lam_{\G}\) for the \(n\)-th power cover \([n]:\G\to\G\).

\begin{defn}\label{defn:chihom}
A complex $G\in \Db((V^\vee)^\times, \Lam)$ is called \emph{$\chi$-homogeneous} if $\mu_{(V^\vee)^\times}^*G\simeq \mathcal{K}_\chi\boxtimes G$ under the scaling map $\mu_{(V^\vee)^\times}\colon \G \times (V^\vee)^\times\to (V^\vee)^\times$. We define similarly for objects in $\Db(\Vt, \Lam)$. We use $\Db((V^\vee)^\times, \Lam)_\chi$ to denote the full subcategory of $\chi$-homogeneous complexes, and similarly \(\Db(\Vt,\Lam)_{\chi^{-1}}\). We also write \(\Perv((V^\vee)^\times,\Lam)_\chi\) and \(\Perv(\Vt,\Lam)_{\chi^{-1}}\) for the corresponding full subcategories of homogeneous perverse sheaves.
\end{defn}

For the action \(\widetilde\mu:\G\times Z\to Z\) with \(\widetilde\mu(t,v,s)=(t^{-1}v,ts)\), and the action $\mu_V\colon \G\times\Vt\to \Vt$, we have a Cartesian diagram as follows. Assume that $G$ is \(\chi\)-homogeneous on \((V^\vee)^\times\), proper base change gives
\[
 \begin{tikzcd}[row sep=1.5em, column sep=2.2em, baseline=(current bounding box.center)]
 \G\times Z \ar[r,"\widetilde\mu"] \ar[d,"\mathrm{id}\times b"'] & Z \ar[d,"b"] \\
 \G\times\Vt \ar[r,"\mu_V"'] & \Vt
 \end{tikzcd}
 \qquad
 \begin{aligned}
 \mu_V^*\cR(G)
 &\simeq R(\mathrm{id}\times b)_!\,\widetilde\mu^*a^*G[N-1]\\
 &\simeq R(\mathrm{id}\times b)_!(\mathcal K_{\chi^{-1}}\boxtimes a^*G)[N-1]\\
 &\simeq \mathcal K_{\chi^{-1}}\boxtimes\cR(G),
 \end{aligned}
\]
and a similar computation holds for \(Rb_*a^*G[N-1]\) using smooth base change since \(\mu_V\) is smooth. Thus both $\cR(G)$ and \(Rb_*a^*G[N-1]\) are \(\chi^{-1}\)-homogeneous on \(\Vt\) whenever \(G\) is \(\chi\)-homogeneous on \((V^\vee)^\times\).

\begin{prop}\label{prop:radon}
For every \(G\in\Db((V^\vee)^\times,\Lam)_\chi\), there are natural isomorphisms
\begin{equation}\label{incinv}
 \cR^2(G)\xrightarrow{\ \sim\ }G(1-N),\qquad \cR(G)\simeq Rb_*a^*G[N-1].
\end{equation}
Moreover, \(\cR\) preserves the perverse bounds \({}^pD^{\le 0}\) and \({}^pD^{\ge 0}\) on \(\Db((V^\vee)^\times,\Lam)_\chi\), and restricts to an exact equivalence
\[
 \cR\colon\Perv\bigl((V^\vee)^\times,\Lam\bigr)_\chi\xrightarrow{\ \sim\ }\Perv(\Vt,\Lam)_{\chi^{-1}}
\]
that preserves simple perverse sheaves.
\end{prop}

\begin{proof}
Consider the double incidence variety \(Z_2=Z\times_{\Vt}Z=\{(v,s,w):\langle v,s\rangle=\langle w,s\rangle=1\}\), fitting into the following diagram with Cartesian middle square:
\[
 \begin{tikzcd}[row sep=1.5em, column sep=1.6em]
  && Z_2 \ar[dl] \ar[dr]
  \ar[ddll,bend right=26,"r_1"'] \ar[ddrr,bend left=26,"r_2"] \\
  & Z \ar[dl,"a"] \ar[dr,"b"'] && Z \ar[dl,"b"] \ar[dr,"a"'] \\
  (V^\vee)^\times && \Vt && (V^\vee)^\times
  \end{tikzcd}
\]
Now proper base change gives
\begin{align*}
 \cR^2(G) &= Ra_!b^*\bigl(Rb_!a^*G[N-1]\bigr)[N-1]\\
          &\simeq Rr_{2!}r_1^*G[2N-2].
\end{align*}

Let $\delta: Z\hookrightarrow Z_2$ be the closed diagonal embedding sending $(v, s)$ to $(v, s, v)$. Thus $r_1\circ \delta=r_2\circ\delta=a$. We have adjunction \(r_1^*G\to\delta_*\delta^*r_1^*G=\delta_!a^*G\) and then applying \(Rr_{2!}(-)[2N-2]\) gives a natural morphism
\begin{equation}\label{radonmap}
 \cR^2(G)\simeq Rr_{2!}r_1^*G[2N-2] \longrightarrow Ra_!a^*G[2N-2] \xrightarrow{\ \sim\ } G(1-N),
\end{equation}
where the last arrow is the trace isomorphism for the affine space bundle map \(a\) of rank \(N-1\), obtained from \(a^!G\simeq a^*G[2N-2](N-1)\).

To show that~\eqref{radonmap} is an isomorphism, consider the map
\[
q\colon Z_2\setminus\delta(Z)\longrightarrow\PP(V^\vee)\times(V^\vee)^\times,  \qquad (v,s,w)\longmapsto([v],w).
\]
If the fiber $q^{-1}([v],w)$ is nonempty, then $v$ and $w$ must be linearly independent. For such a fiber, choosing a representative $v$, we have 
\[
q^{-1}([v],w)=\{(tv,s,w):t\in\G,\ \langle v,s\rangle=t^{-1},\ \langle w,s\rangle=1\}\simeq\G\times\A^{N-2},
\]
on which $r_1^*G$ is pulled back from $\mathcal{K}_\chi \otimes G_v$. Now by localization at $0\in \A^1$, we see that \(R\Gamma_c(\G,\mathcal K_\chi)=0\). Hence $Rq_!$ annihilates $r_1^*G|_{Z_2\setminus\delta(Z)}$. Over $Z_2\setminus\delta(Z)$, $r_2$ factors through $q$, so localization on $Z_2$ at $\delta(Z)$ proves that~\eqref{radonmap} is an isomorphism. By symmetry, \(\cR\) induces an equivalence
\[
 \cR\colon\Db\bigl((V^\vee)^\times,\Lam\bigr)_\chi\xrightarrow{\ \sim\ }\Db\bigl(\Vt,\Lam\bigr)_{\chi^{-1}}
\]
with quasi-inverse \(\cR(N-1)\).

Since $a$ is smooth of relative dimension $N-1$, we have $a^!\simeq a^*[2N-2](N-1)$, so for any \(F\in\Db(\Vt,\Lam)\) and \(G\in\Db((V^\vee)^\times,\Lam)\),
\begin{align*}
 \Hom\bigl(\cR(F)(N-1),\,G\bigr) &\simeq\Hom\bigl(b^*F[N-1](N-1),\,a^!G\bigr)\\
 &\simeq\Hom\bigl(b^*F,\,a^*G[N-1]\bigr)\\
 &\simeq\Hom\bigl(F,\,Rb_*a^*G[N-1]\bigr).
\end{align*}
Restricting to \(\Db(\Vt,\Lam)_{\chi^{-1}}\) and \(\Db((V^\vee)^\times,\Lam)_\chi\), this gives the second isomorphism in~\eqref{incinv}, since the right adjoint of an equivalence is its quasi-inverse.

Since \(a^*[N-1]\) is perverse \(t\)-exact and \(b\) is affine, Artin vanishing \cite[4.1.1--4.1.2]{BBD}, \cite[Theorem~10.3.8]{KS} gives
\begin{align*}
 G\in{}^pD^{\ge 0}\bigl((V^\vee)^\times\bigr)
  &\quad\Longrightarrow\quad
  \cR(G)=Rb_!a^*G[N-1]\in{}^pD^{\ge 0}(\Vt),\\
 G\in{}^pD^{\le 0}\bigl((V^\vee)^\times\bigr)
  &\quad\Longrightarrow\quad
  Rb_*a^*G[N-1]\in{}^pD^{\le 0}(\Vt).
\end{align*}
By \eqref{incinv}, \(\cR\) preserves the perverse bounds \({}^pD^{\le 0}\) and \({}^pD^{\ge 0}\) on \(\Db((V^\vee)^\times,\Lam)_\chi\), and by symmetry the same holds for its quasi-inverse \(\cR(N-1)\) on \(\Db(\Vt,\Lam)_{\chi^{-1}}\).

Finally, let \(\operatorname{pr}_2\colon\G\times(V^\vee)^\times\to(V^\vee)^\times\) denote the second projection, and let \(F\) be a perverse subquotient of a \(\chi\)-homogeneous perverse sheaf \(G\) on \((V^\vee)^\times\). Then \((\mathcal K_{\chi^{-1}} \boxtimes\Lam)\otimes \mu_{(V^\vee)^\times}^*F[1]\) is a perverse subquotient of \((\mathcal K_{\chi^{-1}}\boxtimes\Lam) \otimes \mu_{(V^\vee)^\times}^*G[1] \simeq\operatorname{pr}_2^*G[1]\). By \cite[4.2.6.2]{BBD}, the essential image of \(\operatorname{pr}_2^*[1]\) on perverse sheaves is closed under taking subquotients, so
\[
 (\mathcal K_{\chi^{-1}}\boxtimes\Lam) \otimes \mu_{(V^\vee)^\times}^*F[1] \simeq \operatorname{pr}_2^*F'[1]
\]
for some \(F'\in\Perv((V^\vee)^\times,\Lam)\). Restricting to \(\{1\}\times(V^\vee)^\times\) gives \(F'\simeq F\), so \(F\) is \(\chi\)-homogeneous. Hence the full subcategory \(\Perv((V^\vee)^\times,\Lam)_\chi\subset\Perv((V^\vee)^\times,\Lam)\) of \(\chi\)-homogeneous perverse sheaves is closed under subquotients; in particular, it is an abelian subcategory in which an object is simple if and only if it is simple in \(\Perv((V^\vee)^\times,\Lam)\). By the same argument, the analogous statement holds for \(\Perv(\Vt,\Lam)_{\chi^{-1}}\subset\Perv(\Vt,\Lam)\). Since \(\cR\) restricts to an equivalence
\[
 \Perv\bigl((V^\vee)^\times,\Lam\bigr)_\chi\xrightarrow{\ \sim\ }\Perv(\Vt,\Lam)_{\chi^{-1}},
\]
this equivalence is exact and preserves simple perverse sheaves.
\end{proof}

\subsection{Perverse exactness and full faithfulness}\label{sec:defT}

We return to our projective variety \(Y\) and linear system \(V\subseteq H^0(Y,L^m)\) of dimension \(N\). Recall that \(V\) defines a closed immersion \(\iota_V\colon Y\hookrightarrow\PP(V^\vee)\). This embedding lifts to a closed embedding of the punctured affine cone \(i:C(Y)^\times\hookrightarrow(V^\vee)^\times\), where \(C(Y)^\times=(L^{-m})^\times\) with projection \(\pi:C(Y)^\times\to Y\), equipped with the finite \'etale \(\mu_n(k)\)-cover
\[
 \nu:\widetilde C(Y)^\times=(L^{-m/n})^\times\longrightarrow C(Y)^\times, \quad w\longmapsto w^n,\qquad
 \begin{tikzcd}[row sep=1.4em, column sep=1.3em, baseline=(current bounding box.center)]
 & \widetilde C(Y)^\times \ar[d,"\nu"] \\
 & C(Y)^\times \ar[dl,"\pi"'] \ar[dr,hook,"i"] \\
 Y && (V^\vee)^\times
 \end{tikzcd}
\]
where \(\mu_n(k)\) acts by scalar multiplication on \(w\). Let \(\cE_{\chi^{-1}}=(\nu_*\Lam_{\widetilde C(Y)^\times})_{\chi^{-1}}\) be its \(\chi^{-1}\)-isotypic summand. Under natural scaling on \(C(Y)^\times\), \(\cE_{\chi^{-1}}\) is \(\chi^{-1}\)-homogeneous, because scaling \((t,w)\mapsto tw\) on \(\G\times\widetilde C(Y)^\times\) satisfies \((tw)^n=t^n w^n\), so pulling back \(\cE_{\chi^{-1}}\) produces \(\mathcal K_{\chi^{-1}}\) on the \(\G\)-factor. Hence \(i_*(\pi^*P[1]\otimes\cE_{\chi^{-1}})\) is \(\chi^{-1}\)-homogeneous on \((V^\vee)^\times\) for every \(P\in\Db(Y,\Lam)\).

We define a transform by
\begin{equation}\label{defT}
 \cT_V(P)=\cR\bigl(i_*(\pi^*P[1]\otimes\cE_{\chi^{-1}})\bigr) \qquad\bigl(P\in\Db(Y,\Lam)\bigr),
\end{equation}
which is \(\chi\)-homogeneous on \(\Vt\).

\begin{prop}\label{Tbefore}
The functor \(\cT_V\) is perverse \(t\)-exact, and its restriction to \(\Perv(Y,\Lam)\) is fully faithful and preserves simple objects.
\end{prop}
\begin{proof}
By Proposition~\ref{prop:radon}, it suffices to check the functor \(P\mapsto i_*(\pi^*P[1]\otimes\cE_{\chi^{-1}})\). Since twisting by \(\cE_{\chi^{-1}}\) is an auto-equivalence and closed pushforward \(i_*\) preserves perverse \(t\)-exactness, full faithfulness and simplicity, we only need to consider the functor \(\pi^*[1]\). 

Because \(\pi:C(Y)^\times\to Y\) is a \(\G\)-torsor, it is smooth of relative dimension \(1\) with connected fibers; hence \(\pi^*[1]\) is perverse \(t\)-exact, commutes with intermediate extension, and preserves irreducibility on smooth strata. For $P, Q \in \Perv(Y, \Lam)$, applying \(\Hom(Q,-)\) to the Gysin triangle
\[
 P\longrightarrow R\pi_*\pi^*P\longrightarrow P[-1](-1) \xrightarrow{+1}
\]
and using \(\Hom(Q,P[-j](-1))=0\) for \(j=1,2\), we have
\[
 \Hom(Q,P) \xrightarrow{\ \sim\ }\Hom(Q,R\pi_*\pi^*P) \simeq\Hom(\pi^*Q[1],\pi^*P[1]),
\]
which holds over any coefficient field \(\Lam\).
\end{proof}

\begin{rem}\label{notder}
Full faithfulness in Proposition~\ref{Tbefore} holds on perverse sheaves, not on the full derived category. For example, on \(Y=\PP^1\) with \(L=\cO(1)\) and rational coefficients, the class \(c_1(\cO(1))\) is nonzero in \(H^2(Y,\Q)\simeq\Ext^2(\Q_Y[1],\Q_Y[1])\), but pulls back to zero on \(C(Y)^\times\), because \(\pi^*L^m\) is trivial and hence \(m\pi^*c_1(\cO(1))=0\).
\end{rem}

\subsection{Stalks via cyclic covers}\label{sec:realization}

To understand the functor $\cT_V$ more clearly, we give an equivalent description of it. Set
\begin{equation}\label{defUY}
 \mathcal U_Y=\{(y,s)\in Y\times\Vt:s(y)\ne 0\},
\end{equation}
with projections \(p:\mathcal U_Y\to Y\) and \(q:\mathcal U_Y\to\Vt\). Let \(\cL^\chi\) be the \(\chi\)-isotypic summand of the pushforward of \(\Lam\) along the universal finite \'etale \(\mu_n(k)\)-cover over $\mathcal{U}_Y$, so that \(\cL^\chi|_{Y\setminus D_s}=\cL_s^\chi\) for each \(s\in\Vt\).

For a point \((y,\lambda)\in C(Y)^\times\) with \(\lambda\in(L^{-m})_y^\times\), the condition \(\langle i(y,\lambda),s\rangle=\lambda(s(y))=1\) forces \(s(y)\ne 0\) and uniquely determines \(\lambda=s(y)^{-1}\). Intersecting the punctured cone \(C(Y)^\times\subset(V^\vee)^\times\) with the affine hyperplanes \(\{\langle v,s\rangle=1\}\) therefore gives an isomorphism \(\mathcal U_Y\xrightarrow{\sim}C(Y)^\times\times_{(V^\vee)^\times}Z\), \((y,s)\mapsto(s(y)^{-1},(i(s(y)^{-1}),s))\), fitting into the diagram with Cartesian middle square:
\[
 \begin{tikzcd}[row sep=1.7em, column sep=1.8em]
 && \mathcal U_Y \ar[dl] \ar[dr]
    \ar[ddll,bend right=28,"p"'] \ar[ddrr,bend left=28,"q"] \\
 & C(Y)^\times \ar[dl,"\pi"] \ar[dr,hook,"i"] && Z \ar[dl,"a"'] \ar[dr,"b"'] \\
 Y && (V^\vee)^\times && \Vt
 \end{tikzcd}
\]
If we pull back the finite \'etale cover \(\nu\colon\widetilde C(Y)^\times\to C(Y)^\times\), \(w\mapsto w^n\), along \(\mathcal U_Y\to C(Y)^\times\), we obtain the cover of \(\mathcal U_Y\) defined by \(w^n=\lambda=s(y)^{-1}\) for \(w\in(L^{-m/n})_y^\times\). Under the change of variables \(z=w^{-1}\in(L^{m/n})_y^\times\), this equation becomes \(z^n=s(y)\), so we recover the universal cyclic cover over \(\mathcal U_Y\). Because this substitution inverts the \(\mu_n(k)\)-action, the pullback of \(\cE_{\chi^{-1}}\) identifies with \(\cL^\chi\). By proper base change for the Cartesian square above, we therefore have natural isomorphisms
\begin{equation}\label{openT}
 \begin{aligned}
 \cT_V P
 &= Rb_!a^*i_*(\pi^*P[1]\otimes\cE_{\chi^{-1}})[N-1]\\
 &\simeq Rq_!(p^*P\otimes\cL^\chi)[N],
 \end{aligned}
\end{equation}
and hence at each \(s\in\Vt\),
\begin{equation}\label{stalk}
 (\cT_V P)_s\simeq R\Gamma_c(Y\setminus D_s,P\otimes\cL_s^\chi)[N].
\end{equation}

\section{Full support and proof of Theorem \texorpdfstring{\ref{main}}{A}}\label{ranksec}

Continued from last section, we show that if $m\geq 3$, then $\cT_V(P)$ has full support for any nonzero $P\in \Perv(Y, \Lam)$ by expressing its generic rank in terms of Euler characteristics of general linear sections of \(Y\).

\subsection{Euler characteristics of general linear sections}
We embed \(Y\subset\PP^r\) using the complete linear system \(H^0(Y,L)\) and extend each \(P\in\Perv(Y,\Lam)\) by zero to \(\PP^r\). For a general linear subspace \(\Pi_i\subset\PP^r\) of codimension \(i\), we set
\[
 a_i(P)=(-1)^i\chi(\Pi_i,P|_{\Pi_i}),\qquad b_i(P)=a_i(P)+2a_{i+1}(P)+a_{i+2}(P),
\]
with \(a_i(P)=0\) for \(i>r\). By inclusion--exclusion, \(b_i(P)=(-1)^i\chi_c(\Pi_i\setminus(H_1\cup H_2),P)\) for two general hyperplanes \(H_1,H_2\subset\PP^r\). Here we use ordinary integer Euler characteristics, even if \(\Lam\) has positive characteristic. For \(P\ne 0\), we let \(d=\dim\supp P\)
and define
\[
 \delta_L(P)=\sum_{Z,\ \dim Z=d}\rk_Z\cH^{-d}(P)\deg_L Z,
\]
where the sum runs over the \(d\)-dimensional irreducible components of \(\supp P\).

We first show the invariance of compactly supported Euler characteristics under tensoring with a tame rank-one local system.

\begin{lem}\label{lem:untwist}
Let \(U\subset Y\) be a locally closed subvariety, and let \(\mathcal K\) be a rank-one local system on \(U\) of order dividing \(n\) invertible in \(k\). Then for every \(P\in\Db(Y,\Lam)\), we have 
\begin{equation}\label{untwist}
 \chi_c(U,P\otimes\mathcal K)=\chi_c(U,P).
\end{equation}
\end{lem}
\begin{proof}
In the Betti setting, \(P\otimes\mathcal K\) and \(P\) have the same constructible function \(x\mapsto\chi(P_x)\), so \eqref{untwist} is immediate from \cite{MacPherson}.

In the \'etale setting, additivity reduces the statement to a single lisse sheaf \(E\) on a smooth locally closed stratum. We choose \(\pi_1\)-stable lattices in \(E\) and \(\mathcal K\) over the ring of integers \(\cO\) of a finite extension of \(\Q_\ell\), and let \(\overline E\) and \(\overline{\mathcal K}\) be their reductions modulo a uniformizer. Since the compactly supported cohomology complex of either lattice is perfect over the discrete valuation ring \(\cO\), its generic and derived special fibers have the same Euler characteristic, so reduction preserves \(\chi_c\).

In characteristic \(p>0\), since \(p\nmid n\), the reduction \(\overline{\mathcal K}\) acts trivially on every \(p\)-element, so \(\overline E\otimes\overline{\mathcal K}\) and \(\overline E\) have the same wild ramification \cite[Definition~5.1]{SY}. Hence \cite[Proposition~0.2]{SY}, which covers characteristic zero as well, gives \eqref{untwist}; see also \cite[Th\'eor\`eme~2.1]{Illusie} and \cite{Vidal}.
\end{proof}

\begin{lem}\label{positive}
For \(0\le i\le r\), for a general tuple \((\Pi_i,u,v)\) of a codimension-\(i\) linear subspace \(\Pi_i\subset\PP^r\) and two linear forms \(u,v\in H^0(Y,L)\), set \(Y_i=Y\cap\Pi_i\) and \(Y_i^\circ=Y_i\setminus\{uv=0\}\), and write \(\cL_{v/u}^\chi =(v/u)^*\mathcal K_\chi\) for the \(\chi\)-isotypic summand of the pushforward of \(\Lam\) along the cover \(z^n=v/u\) on \(Y_i^\circ\). Then
\begin{equation}\label{stdtest}
 b_i(P)=\dim H_c^{-i}(Y_i^\circ,P\otimes\cL_{v/u}^\chi), \qquad H_c^j(Y_i^\circ,P\otimes\cL_{v/u}^\chi)=0\quad(j\ne-i).
\end{equation}
In particular, \(b_i(P)\ge 0\) for all \(i\), while for \(P\ne 0\) we have \(b_d(P)=\delta_L(P)>0\) and \(b_i(P)=0\) for \(i>d\).
\end{lem}

\begin{proof}
By inclusion--exclusion for the two hyperplanes \(u=0\) and \(v=0\), we have
\[
 (-1)^i\chi_c(Y_i^\circ,P) =a_i(P)+2a_{i+1}(P)+a_{i+2}(P)=b_i(P).
\]
In view of Lemma~\ref{lem:untwist}, it remains to show that \(R\Gamma_c(Y_i^\circ,P\otimes\cL_{v/u}^\chi)\) is concentrated in degree \(-i\).

We first show that \(P|_{Y_i}[-i]\) is perverse on \(Y_i\) for a general \(\Pi_i\subset\PP^r\). By induction, it suffices to show that, for a general hyperplane section inclusion $l: Y_1\hookrightarrow Y$ with affine complement $j_1: Y\setminus Y_1\hookrightarrow Y$, \(l^*P[-1]\) is perverse on \(Y_1\). Since a general hyperplane lowers the dimension of every positive-dimensional component of \(\supp\cH^k(P)\) by \(1\) and misses all \(0\)-dimensional supports, we see that \(l^*P[-1]\in{}^pD^{\le 0}(Y_1)\). On the other hand \(j_{1!}j_1^*P\) is perverse by Artin vanishing for the affine open immersion \(j_1\), so the localization triangle
\[
 j_{1!}j_1^*P\longrightarrow P\longrightarrow l_*l^*P\xrightarrow{+1}
\]
gives \(l_*l^*P\in{}^pD^{\ge -1}(Y)\) and hence \(l^*P[-1]\in{}^pD^{\ge 0}(Y_1)\). Thus \(l^*P[-1]\) is perverse.

Fix such a \(\Pi_i\) and a general \(u\in H^0(Y,L)^\times\), and denote \(Y_{i,u}=Y_i\cap\{u\ne 0\}\) so that \(P|_{Y_{i,u}}[-i]\) is perverse on \(Y_{i,u}\). Let \(C(Y_{i,u})^\times=(L^{-1}|_{Y_{i,u}})^\times\) be the punctured affine cone over \(Y_{i,u}\), fitting into
\[
 \begin{tikzcd}[row sep=1.4em, column sep=1.3em]
 & C(Y_{i,u})^\times \ar[dl,"\pi"'] \ar[dr,"j"] \\
 Y_{i,u} && (H^0(Y,L)^\vee)^\times.
 \end{tikzcd}
\]
Define \(\tau\colon(H^0(Y,L)^\vee)^\times\to\A^1\) by  \(\tau(\xi)=\langle\xi,u\rangle\). Because \(C(Y_i)^\times\) is closed in \((H^0(Y,L)^\vee)^\times\) and \(C(Y_{i,u})^\times=C(Y_i)^\times\cap\{\tau\ne 0\}\), \(j\) factors as a closed immersion into the affine open \(\{\tau\ne 0\}\) followed by the affine open immersion \(\{\tau\ne 0\}\hookrightarrow (H^0(Y,L)^\vee)^\times\); hence \(j_!\) is perverse \(t\)-exact by Artin vanishing. Moreover, \(\tau\) maps \(C(Y_{i,u})^\times\) into \(\G\) and satisfies \(\tau(t\xi)=t\tau(\xi)\). Since \(\mathcal K_{\chi^{-1}}\) is multiplicative under \(\G\)-multiplication, the complex
\[
 G=j_!\bigl(\pi^*(P|_{Y_{i,u}}[-i])[1]\otimes\tau^*\mathcal K_{\chi^{-1}}\bigr)
\]
is a \(\chi^{-1}\)-homogeneous perverse sheaf on \((H^0(Y,L)^\vee)^\times\).

Applying Proposition~\ref{prop:radon} to the \((r+1)\)-dimensional vector space \(H^0(Y,L)\), we see that \(\cR(G)\) is a perverse sheaf on \(H^0(Y,L)^\times\). Just as in Section~\ref{sec:realization}, the incidence condition \(\langle\xi,v\rangle=1\) identifies the slice of \(C(Y_{i,u})^\times\) over \(v\in H^0(Y,L)^\times\) with \(Y_i^\circ=Y_{i,u}\cap\{v\ne 0\}\), on which \(\tau(\xi)=u/v=(v/u)^{-1}\); since inversion on \(\G\) pulls \(\mathcal K_{\chi^{-1}}\) back to \(\mathcal K_\chi\), base change gives
\[
 (\cR G)_v\simeq R\Gamma_c(Y_i^\circ,P\otimes\cL_{v/u}^\chi)[r+1-i].
\]
For general \(v\in H^0(Y,L)^\times\), the perverse sheaf \(\cR(G)\) has stalk concentrated in degree \(-(r+1)\), so \(H_c^j(Y_i^\circ,P\otimes\cL_{v/u}^\chi)=0\) for all \(j\ne -i\). In the parameter space of triples \((\Pi_i,u,v)\) with \(u,v\ne 0\), the locus where this vanishing holds is constructible by base change for compactly supported direct image, and our successive choices show that it is dense. Hence it contains a dense open subset, which proves \eqref{stdtest}.

When \(i=d\), the general linear section meets each \(d\)-dimensional component \(Z\) of \(\supp P\) in \(\deg_L Z\) points of its smooth open stratum and is disjoint from all lower dimensional strata. Both additional hyperplanes avoid these points, hence
\[
 b_d(P)=\sum_{Z,\ \dim Z=d}\deg_L Z\cdot\rk_Z\cH^{-d}(P)=\delta_L(P).
\]
For \(i>d\), the general section is disjoint from \(\supp P\), so \(b_i(P)=0\).
\end{proof}

\subsection{Generic rank and full support}
We write \(\rho_{m,V}(P)\) for the generic rank of \(\cH^{-\dim V}(\cT_V P)\).

\begin{prop}\label{rank}
For any nonzero \(P\in\Perv(Y,\Lam)\) with \(d=\dim\supp P\), we have
\begin{equation}\label{degree}
 \rho_{m,V}(P) =\sum_{i=0}^d b_i(P)\frac{(m-1)^{i+1}+(-1)^i}{m}.
\end{equation}
In particular, \(\rho_{m,V}(P)\) is independent of the choice of \(V\), and for \(m\ge 3\),
\[
 \rho_{m,V}(P)\ge \delta_L(P)\frac{(m-1)^{d+1}+(-1)^d}{m}>0,
\]
so \(\cT_V P\) has full support on \(\Vt\).
\end{prop}
\begin{proof}

For any closed embedding \(\iota\colon Y\hookrightarrow\PP^a\), any integer \(t\ge 1\), and a general degree \(t\) hypersurface \(D_t\subset\PP^a\), define
\[
 E_\iota(t)=\chi_c(Y\setminus\iota^{-1}D_t,P)=\chi_c(\PP^a\setminus D_t,\iota_*P).
\]
For any \(F\in\Db(\PP^a,\Lam)\), we also write \(b_j(F)=(-1)^j\chi_c(\Pi_j\setminus(H_1\cup H_2),F)\) for a general codimension-\(j\) linear subspace \(\Pi_j\subset\PP^a\) and two general hyperplanes \(H_1,H_2\subset\PP^a\).

In both settings there is an additive invariant
\(\gamma(F)\in A_*(\PP^{a})_\Q\simeq\Q^{a+1}\) through which \(b_0(F),\ldots,b_a(F)\) and \(\chi_c(\PP^a\setminus D_t,F)\) factor as linear functionals on \(A_*(\PP^a)_\Q\):
\begin{itemize}[nosep]
\item \emph{Betti.} We take the MacPherson class \(c_*(\varphi_F)\) of the constructible function \(\varphi_F(x)=\chi(F_x)\) \cite{MacPherson}, using \cite[Proposition~2.6]{Aluffi} and the \(t\)-th Veronese embedding for \(D_{t}\).
\item \emph{\'Etale.} We use the characteristic class $cc(F)$ of \cite[Sections~3.1.2 and~3.3, especially Theorem~3.3.3 and Lemmas~3.3.6--3.3.7]{PZZ}.
\end{itemize}

Consider the \(a+1\) shifted constant sheaves \(Q_i=\Lam_{\PP^i}[i]\) on linear subspaces \(\PP^i\subset\PP^{a}\) for \(0\le i\le a\). For a general codimension-\(j\) subspace \(\Pi_j\subset\PP^a\) and two general hyperplanes \(H_1,H_2\subset\PP^a\), we have
\[
 (\PP^i\cap\Pi_j)\setminus(H_1\cup H_2)\simeq
 \begin{cases}
  \varnothing, & j>i,\\
  \mathrm{pt}, & j=i,\\
  \A^{i-j-1}\times\G, & j<i.
 \end{cases}
\]
Since \(\chi_c(\A^{i-j-1}\times\G,\Lam)=0\) and \(Q_i\) is shifted by \([i]\), this gives
\[
 b_j(Q_i)=\delta_{ij}\qquad(0\le i,j\le a).
\]

Since \(\dim_\Q A_*(\PP^{a})_\Q=a+1\), the classes \(\gamma(Q_0),\ldots,\gamma(Q_{a})\) form a basis of \(A_*(\PP^{a})_\Q\) dual to the linear functionals induced by \(b_0,\ldots,b_a\). Therefore \(\gamma(\iota_*P)=\sum_{i=0}^d b_i(\iota_*P)\,\gamma(Q_i)\), since \(b_i(\iota_*P)=0\) for \(i>d\). Applying the linear functional induced by \(\chi_c(\PP^{a}\setminus D_{t},-)\) to this equality gives
\[
 E_\iota(t) =\sum_{i=0}^d b_i(\iota_*P)\,\chi_c(\PP^i\setminus D_{t},Q_i).
\]

For \(i=0\), \(\chi_c(\PP^0\setminus D_{t},Q_0)=1\). For \(i\ge 1\), a general smooth degree-\(t\) hypersurface \(D_{t}\subset\PP^i\) lifts to characteristic zero, where \(c(T_{D_{t}})=(1+H)^{i+1}(1+tH)^{-1}|_{D_{t}}\) with \(H=c_1(\cO(1))\), thus
\[
 \chi_c(\PP^i\setminus D_{t},Q_i)
 =(-1)^i\bigl(\chi(\PP^i)-\chi(D_{t})\bigr)
 =(-1)^i\int_{\PP^i}\frac{(1+H)^{i+1}}{1+tH}
 =\frac{(t-1)^{i+1}+(-1)^i}{t}.
\]
So for every integer \(t\ge 1\),
\begin{equation}\label{polyE}
E_\iota(t)=\sum_{i=0}^d b_i(\iota_*P)\frac{(t-1)^{i+1}+(-1)^i}{t}.
\end{equation}

Since \((t-1)^{i+1}+(-1)^i\) vanishes at \(t=0\), each coefficient in \eqref{polyE} is a polynomial in \(t\), so \(E_\iota(t)\in\Q[t]\). Now compare the two closed embeddings \(\iota_L\colon Y\hookrightarrow\PP(H^0(Y, L)^\vee)=\PP^r\) and \(\iota_V\colon Y\hookrightarrow\PP(V^\vee)\). For all $t\gg 0$, both restriction maps
\[
 \operatorname{Sym}^{mt}H^0(Y, L)\longrightarrow H^0(Y,L^{mt})\longleftarrow\operatorname{Sym}^t V
\]
are surjective, so for both embeddings a general hypersurface cuts out the zero locus of a general section in \(H^0(Y,L^{mt})\). Hence \(E_{\iota_V}(t)=E_{\iota_L}(mt)\) for all large integers \(t\), and therefore identically as polynomials in \(t\). For \(t=1\), a general hyperplane for \(\iota_V\) cuts out \(D_s\) for a general \(s\in\Vt\). Since \(\cT_V P\) is perverse, its generic stalk is concentrated in degree \(-N\), so by Proposition~\ref{Tbefore}, \eqref{stalk}, and Lemma~\ref{lem:untwist} we have
\[
 \rho_{m,V}(P)=E_{\iota_V}(1)=E_{\iota_L}(m)=\sum_{i=0}^d b_i(P)\frac{(m-1)^{i+1}+(-1)^i}{m},
\]
which proves \eqref{degree}.

Since \(b_i(P)\ge 0\) and \(b_d(P)=\delta_L(P)>0\) by Lemma~\ref{positive}, we see that $\rho_{m,V}(P)>0$ if $m\geq 3$.
\end{proof}

\begin{rem}\label{rem:sharp}
The threshold \(m\ge 3\) in Proposition~\ref{rank} is sharp. When the sign character is available and \(m=n=2\), formula \eqref{degree} becomes
\[
 \rho_{2,V}(P)=\sum_{i\text{ even}}b_i(P).
\]
For \(Y=\PP^1\), \(L=\cO(1)\), and \(P=\Lam[1]\), we have \(\rho_{2,V}(P)=0\). Indeed, for a general section \(s\in H^0(\PP^1,\cO(2))\), the complement \(\PP^1\setminus D_s\) is isomorphic to \(\G\) and \(\cL_s^\chi\) is the nontrivial quadratic rank-one local system, whose compactly supported cohomology vanishes; hence \(\cT_V P\) is supported on a proper closed subvariety of \(\Vt\).
\end{rem}

\subsection{Proof of Theorem \texorpdfstring{\ref{main}}{A}}\label{embedding}

\begin{proof}[Proof of Theorem~\ref{main}]
By \cite[Theorem~4.3.1]{BBD}, every perverse sheaf has finite length, so replacing \(\cS\) by the finite set of all simple composition factors of its objects does not change \(\cA_{\cS}\); we may therefore assume that every object in \(\cS\) is simple. For each simple object $P$ in $\cS$, $\cT_V(P)$ is also a simple perverse sheaf on $\Vt$ by~Proposition~\ref{Tbefore} and has full support by Proposition~\ref{rank}. We choose a dense open subset $j: U \hookrightarrow \Vt$ such that $\cT_V(P)$ is a shifted local system on $U$ for any $P\in \cS$. Now we define 
\[
\phiu: \cA_{\cS}\longrightarrow \Loc(U,\Lam), \qquad \phiu(P)=j^*\cT_V(P)[-N],
\]
which is exact, and \eqref{stalk} gives \eqref{Phi} together with the vanishing of cohomology in nonzero degree.

Since no simple composition factor of $\cT_V P$ is supported outside $U$, we have $\cT_V P=\ip\bigl(\phiu(P)[N]\bigr)$. The intermediate extension is fully faithful by~\cite[1.4.22--1.4.26]{BBD}, then Proposition~\ref{Tbefore} gives 
\[
 \Hom_{\Perv(Y)}(P,Q) \simeq\Hom_{\Loc(U)}\bigl(\phiu(P),\phiu(Q)\bigr).
\]
This proves that $\phiu$ is fully faithful. The restriction of a simple perverse sheaf of full support to \(U\) is a shifted irreducible local system, so $\phiu$ preserves simple objects. To show that the essential image of $\phiu$ is closed under taking subquotient objects, we use the following argument.

For an exact fully faithful functor $\Psi: \mathcal B_1\to\mathcal B_2$ between two finite length abelian categories which preserves simple objects, the essential image of $\Psi$ is closed under subquotients. Indeed, for a proper subobject $B\subseteq \Psi(A)$, we can choose a simple quotient $\Psi(A)/B\twoheadrightarrow S$.  Applying \(\Psi\) to a composition series of \(A\) produces a composition series of \(\Psi(A)\), so by the Jordan--H\"older theorem \(S\simeq\Psi(A_0)\) for some simple object \(A_0\in\mathcal B_1\). By fullness, \(\Psi(A)\twoheadrightarrow S\simeq\Psi(A_0)\) gives an epimorphism \(A\twoheadrightarrow A_0\) whose kernel \(A_1\) has smaller length and satisfies \(B\subset\Psi(A_1)\). By induction on the colength of $B$, we see that the essential image is closed under taking subobjects, and closure under quotients follows by exactness.
\end{proof}

\section{Decomposition and relative hard Lefschetz over \texorpdfstring{\(\C\)}{C}}\label{images}

\subsection{Proper pushforwards and double covers}

We first give a general construction.

We continue with notations \(Y\), \(L\), \(m\), \(n\), \(\chi\), and \(V\) as in Sections~\ref{intro} and~\ref{fouriersec}. For any proper morphism \( f :X\to Y\), we define \(\mathcal U_X=X\times_Y\mathcal U_Y =\{(x,s)\in X\times\Vt:s(f(x))\ne 0\}\) using \eqref{defUY}, and consider the finite cyclic cover \(\mathscr X=\{(x,z,s):s\in\Vt,\ z\in(f^*L^{m/n})_x,\ z^n=s(f(x))\}\) with its projection \(\pi_{\mathscr X}\colon\mathscr X\to X\times\Vt\), \((x,z,s)\mapsto(x,s)\), fitting into the diagrams below, in which the left square is Cartesian:
\[
 \begin{tikzcd}[row sep=1.7em, column sep=2.4em, baseline=(current bounding box.center)]
 \mathcal U_X \ar[r,"f_{\mathcal U}"'] \ar[d,"p_X"'] \ar[rr,bend left=28,"q_X"]
   & \mathcal U_Y \ar[r,"q"'] \ar[d,"p"]
   & \Vt \\
 X \ar[r,"f"'] & Y
 \end{tikzcd}
 \qquad\qquad
 \begin{tikzcd}[row sep=1.5em, column sep=1.2em, baseline=(current bounding box.center)]
 & \mathscr X \ar[dl,"r_X"'] \ar[dr,"g_X"] \\
 X && \Vt
 \end{tikzcd}
\]
Since \(Y\) is projective and \(f\) is proper, \(g_X\) is also proper. Moreover, \(r_X\) is smooth of relative dimension \(N\). Indeed, because \(V\) is base-point-free, if we allow \(s=0\), the equation \(s(f(x))=z^n\) cuts out an affine hyperplane in \(V\) for each \((x,z)\in\Tot(f^*L^{m/n})\); this defines an affine space bundle of rank \(N-1\) over the line bundle \(\Tot(f^*L^{m/n})\) on \(X\), and \(\mathscr X\) is its open complement where \(s\ne 0\).

Next, consider the finite cover \(\pi_{\mathscr X}\colon\mathscr X\to X\times\Vt\). Over the open subset \(\mathcal U_X\subset X\times\Vt\), it is the pullback of the universal finite \'etale cover of \(\mathcal U_Y\), so the \(\chi\)-isotypic summand \((\pi_{\mathscr X*}\Lam)_\chi\) restricts to \(f_{\mathcal U}^*\cL^\chi\). Over the complementary branch locus \(s(f(x))=0\), each fiber of \(\pi_{\mathscr X}\) is a single underlying point fixed by \(\mu_n(k)\); since \(\chi\) is nontrivial, the stalk of \((\pi_{\mathscr X*}\Lam)_\chi\) vanishes there. Thus \((\pi_{\mathscr X*}\Lam)_\chi\) is the extension by zero of \(f_{\mathcal U}^*\cL^\chi\) from \(\mathcal U_X\) to \(X\times\Vt\). By proper base change and the projection formula, we obtain
\begin{equation}\label{propertransform}
 \begin{aligned}
 \cT_V(Rf_*K)
 &\simeq Rq_!(p^*Rf_*K\otimes\cL^\chi)[N]\\
 &\simeq Rq_!(Rf_{\mathcal U *}p_X^*K\otimes\cL^\chi)[N]\\
 &\simeq Rq_{X!}(p_X^*K\otimes f_{\mathcal U}^*\cL^\chi)[N]\\
 &\simeq (Rg_{X*}r_X^*K)_{\chi}[N]
 \end{aligned}
\end{equation}
for every \(K\in\Db(X,\Lam)\). This isomorphism is functorial in \(K\).

Now let \(k=\C\) and assume further that \(X\) is a smooth projective variety of pure dimension \(d\) and \(f\) is projective. We consider \(P=\Lam_X[d]\) with \(\Lam=\Q\) or \(\C\), and take \(n=2\) with \(\chi:\mu_2(\C)\to\Lam^\times\) the sign character and \(V=H^0(Y,L^4)\). For \(s\in\Vt\), the fiber \(X_s\) of \(g_X\) over \(s\) is the double cover
\[
  \rho_s:X_s=\{(x,z):z\in(f^*L^2)_x,\ z^2=s(f(x))\} \longrightarrow X.
\]
Since \(r_X\) is smooth and \(X\) is smooth, \(\mathscr X\) is smooth; by generic smoothness, there is a dense open subset \(U\subset\Vt\) over which the family \(g=g_X|_U\colon\mathscr X_U\to U\) is smooth and projective. We shrink \(U\) if necessary so that Theorem~\ref{main} applies to all \(\pH^i Rf_*P\).

\begin{prop}\label{prop:smoothcase}
Assume that $X$ is smooth projective and $f$ is a projective morphism. For \(P=\Lam_X[d]\), there are natural isomorphisms of local systems on \(U\),
\[
      \phiu(\pH^i Rf_*P)\simeq(R^{d+i}g_*\Lam)^-.
\]
Moreover, for any \(\alpha\in H^q(X,\Lam)\), these isomorphisms commute with cup product with $\alpha$ and \(\rho_s^*\alpha\) on each fiber at \(s\in U\).

As consequences, each \(\pH^i Rf_*P\) is semisimple, the relative hard Lefschetz \eqref{rhl} holds for every \(f\)-ample line bundle \(M\), and there is a decomposition
\begin{equation}\label{split}
              Rf_*P\simeq\bigoplus_i(\pH^i Rf_*P)[-i].
\end{equation}
\end{prop}
\begin{proof}
Writing \(j:U\hookrightarrow\Vt\), the isomorphism \eqref{propertransform} restricts to
\begin{equation}\label{before}
 j^*\cT_V(Rf_*P)\simeq(Rg_*\Lam)^-[d+N].
\end{equation}
Since \(\cT_V\) is perverse exact and the cohomology sheaves of \(Rg_*\Lam\) are local systems, applying \(\pH^i\) to \eqref{before} gives
\[
 \phiu(\pH^i Rf_*P)[N] \simeq j^*\cT_V(\pH^i Rf_*P) \simeq (R^{d+i}g_*\Lam)^-[N].
\]
Compatibility with cup products follows from the naturality of
\eqref{propertransform} for the morphisms \(P\to P[q]\).

By Deligne's semisimplicity theorem for smooth projective families \cite[Proposition~4.2.5 and Theorem~4.2.6]{HodgeII}, the local system \(R^{d+i}g_*\Lam\) is semisimple. Hence the isotypic part \((R^{d+i}g_*\Lam)^-\) is also semisimple, so Theorem~\ref{main} implies that \(\pH^i Rf_*P\) is semisimple.

Let \(M\) be an \(f\)-ample line bundle on \(X\). For \(t\gg 0\), the line bundle \(M'=M\otimes f^*L^t\) is ample on \(X\) \cite[Tag~0892]{Stacks}. On the other hand, for every \(i\), the morphism
\begin{gather*}
 \pH^iRf_*P\xrightarrow{\ f^*c_1(L)\ }\pH^{i+2}Rf_*P
\end{gather*}
is zero. Thus \(c_1(M)\) and \(c_1(M')\) induce the same operators on \(\pH^*Rf_*P\), and by the compatibility of cup product, \(\rho_s^*c_1(M')\) and \(\rho_s^*c_1(M)\) induce the same operators on \(H^*(X_s,\Lam)^-\).

Since \(\rho_s\) is finite, \(\rho_s^*M'\) is ample on \(X_s\), and ordinary hard Lefschetz commutes with the involution, which gives isomorphisms
\[
 (\rho_s^*c_1(M))^r=(\rho_s^*c_1(M'))^r: H^{d-r}(X_s,\Lam)^-\xrightarrow{\ \sim\ }H^{d+r}(X_s,\Lam)^-.
\]
By cup-product compatibility and Theorem~\ref{main}, \(\phiu\) reflects these isomorphisms, giving \eqref{rhl}. Finally, Deligne's Lefschetz splitting criterion \cite{Del68,DelSplit}, in the form of \cite[Theorem~5.3.1]{dCMsurvey}, gives \eqref{split}.
\end{proof}

\subsection{Proof of Theorem \texorpdfstring{\ref{appl}}{B}}\label{reductions}
We first record two standard lemmas also used in Section~\ref{arith}.

\begin{lem}\label{lem:locality}
Let \(F\) be a perverse sheaf on a variety \(S\) over \(k\), in either the Betti or \'etale setting. If \(F\) is semisimple on each open subset of a Zariski open cover of \(S\), then \(F\) is semisimple.
\end{lem}
\begin{proof}
We do induction on \(\dim\supp F\), following \cite{deC}. We replace \(S\) by \(\supp F\), then choose a smooth dense open \(j:U\hookrightarrow S\) such that on each connected component of $U$, \(j^*F\) is a shifted local system. We also denote the complement inclusion by \(i:Z\hookrightarrow S\). Consider the natural composition
\[
 i_*\pH^0i^!F\longrightarrow F\longrightarrow i_*\pH^0i^*F.
\]
On each open subset \(W\) of the cover, \(F|_W\) is a direct sum of simple perverse sheaves; on each simple summand, this composition is the identity if its support lies in \(Z\cap W\) and zero otherwise. Hence the composition is an isomorphism locally, and hence an isomorphism globally. Thus \cite[1.4.25]{BBD} gives
\[
 F\simeq \ip j^*F\oplus i_*\pH^0i^!F.
\]
Now the first summand is semisimple since every nonempty open subset of a smooth connected variety induces a surjection on fundamental groups. The second is semisimple by induction.
\end{proof}

\begin{lem}\label{universal}
In either the Betti or \'etale setting over \(k\), let \(\mathcal C\) be a class of perverse sheaves with characteristic zero coefficients, which is stable under open restriction and shifted pullback along projective bundles. If \(\pH^0Rf_*P\) is semisimple for every projective morphism \(f:X\to S\) and every \(P\in\mathcal C\), then relative hard Lefschetz
\[
 \eta^r:\pH^{-r}Rf_*P\xrightarrow{\ \sim\ }\pH^rRf_*P(r)
 \qquad(r\ge 0)
\]
holds for every such pair \((f,P)\) and every \(f\)-ample line bundle \(M\) with \(\eta=c_1(M)\), where the Tate twist can be omitted in the Betti setting.
\end{lem}
\begin{proof}
The question is local on $S$, so we may assume that $S$ is affine. We also assume that $f$ factors through a closed embedding $X\hookrightarrow S\times \PP^e$ with $e\geq 1$, induced by a power of $M$. Since the coefficients have characteristic zero, we may replace $M$ by this power. Consider the universal hyperplane family
\[
 \mathcal I=\{(x,H):x\in X\cap(S\times H)\},\qquad
 \begin{tikzcd}[row sep=1.4em, column sep=1.2em, baseline=(current bounding box.center)]
 & \mathcal I \ar[dl,"p"'] \ar[dr,"q"] \\
 X && S\times(\PP^e)^\vee
 \end{tikzcd}
\]
with \(q(x,H)=(f(x),H)\), \(p\) is a \(\PP^{e-1}\)-bundle and \(q\) is projective, so \(\pH^0Rq_*p^*P[e-1]\) is semisimple. Since this is the only role of purity in \cite[5.4.14]{BBD}, the largest subobject pulled back from \(S\) maps isomorphically onto the largest such quotient; hence \cite[5.4.11--5.4.14]{BBD} gives the case \(r=1\), and the induction in \cite[5.4.15]{BBD} yields all \(r\). For the Betti restriction and Gysin morphisms, see \cite[Propositions~4.7.8--4.7.9]{dCM}.
\end{proof}

The proof of Theorem~\ref{appl} proceeds by standard successive reductions, following \cite{BBD,deC,Sawin}.

\begin{proof}[Proof of Theorem~\ref{appl}]
We first treat the case \(P=\Lam_X[d]\) with \(X\) smooth of pure dimension \(d\), which can be also assumed to be connected by additivity. Assume first that \(f\) is projective. To show that \(\pH^iRf_*\Lam_X[d]\) is semisimple, by Lemma~\ref{lem:locality}, we can take $S$ to be an affine variety and assume that $S\hookrightarrow Y$ is an inclusion into a projective variety. Let \(\overline X\subset Y\times\PP^e\) be the closure of \(X\hookrightarrow S\times\PP^e\) with projection \(\bar f:\overline X\to Y\), and take a resolution of singularities \(\pi:\widetilde X\to\overline X\) \cite{Hir} that is an isomorphism over the smooth open subset \(X=\bar f^{-1}(S)\). Thus
\[
 \widetilde X\xrightarrow{\ \pi\ }\overline X  \xrightarrow{\ \bar f\ }Y,\qquad  R(\bar f\circ\pi)_*\Lam_{\widetilde X}[d]\big|_{S}  \simeq Rf_*\Lam_X[d].
\]
Proposition~\ref{prop:smoothcase} for \(\bar f\circ\pi\) gives semisimplicity of \(\pH^iRf_*\Lam_X[d]\). Lemma~\ref{universal} for shifted constant sheaves on smooth varieties gives~\eqref{rhl}, and Deligne's splitting criterion gives the splitting of \(Rf_*\Lam_X[d]\).

For general proper \(f\), Chow's lemma \cite[Tag~0203]{Stacks} and resolution of singularities give a birational \(a:T\to X\) with \(T\) smooth and \(a,f\circ a\) projective. By the splitting of \(Ra_*\Lam_T[d]\), we have 
\[
 \Lam_X[d]\mid Ra_*\Lam_T[d]  \quad\Longrightarrow\quad  Rf_*\Lam_X[d]\mid R(fa)_*\Lam_T[d],
\]
where \(\mid\) denotes a direct summand, so \(Rf_*\Lam_X[d]\) is semisimple.

To pass from constant sheaves on smooth varieties to arbitrary perverse sheaves of geometric origin, it suffices to show that every simple perverse sheaf \(P\) of geometric origin on \(X\) is a direct summand of \(Ra_*\Lam_T[i]\) for some proper morphism \(a\colon T\to X\) with \(T\) smooth and connected and some \(i\in\mathbb Z\). Following \cite[Proposition~4.24 and Corollary~4.26]{Sawin}, we deduce this from the definition of geometric origin by showing that the complexes built from such summands are stable under the six operations.

Specifically, for each variety \(X\), let \(\mathcal G_X\) be the set of simple perverse sheaves \(P\) on \(X\) satisfying \(P\mid Ra_*\Lam_T[i]\) for some proper morphism \(a\colon T\to X\) with \(T\) smooth and connected and some \(i\in\mathbb Z\). Let \(\mathcal M_X\subset\Db(X,\Lam)\) be the full triangulated subcategory of complexes whose simple perverse constituents all lie in \(\mathcal G_X\). Then \(\mathcal M_X\) is closed under direct summands, and by the smooth case proved above, \(Ra_*\Lam_T\in\mathcal M_X\) for every proper morphism \(a\colon T\to X\) with \(T\) smooth.

We first claim that \(Rb_!\Lam_Z\in\mathcal M_X\) for every morphism \(b\colon Z\to X\). We argue by induction on \(\dim Z\). We may assume that \(Z\) is reduced, with smooth dense open locus \(U\) and closed complement \(Z_1=Z\setminus U\). By Nagata compactification \cite[Tag~0F41]{Stacks} and resolution of singularities, \(b|_U\) factors as a dense open immersion \(U\hookrightarrow\widetilde U\) into a smooth variety \(\widetilde U\) followed by a proper morphism \(\tilde b\colon\widetilde U\to X\), with \(Z_2=\widetilde U\setminus U\) of dimension strictly smaller than \(\dim Z\). We then have two localization triangles
\begin{align*}
 R(b|_U)_!\Lam_U &\longrightarrow Rb_!\Lam_Z \longrightarrow R(b|_{Z_1})_!\Lam_{Z_1}\xrightarrow{+1},\\
 R(b|_U)_!\Lam_U &\longrightarrow R\tilde b_*\Lam_{\widetilde U} \longrightarrow R(\tilde b|_{Z_2})_!\Lam_{Z_2}\xrightarrow{+1}.
\end{align*}
Here \(R\tilde b_*\Lam_{\widetilde U}\in\mathcal M_X\) by the smooth proper case, while the terms for \(Z_1\) and \(Z_2\) lie in \(\mathcal M_X\) by the induction hypothesis. Hence \(Rb_!\Lam_Z\in\mathcal M_X\), proving the claim.

We now verify that the subcategories \(\mathcal M_X\) are stable under the six operations. Since every complex in \(\mathcal M_X\) is built from shifts of objects in \(\mathcal G_X\) by extensions, it suffices to check \(\DD\), \(\boxtimes\), \(Ru_!\), and \(g^*\) on generators \(P\in\mathcal G_X\). Suppose that \(P\mid Ra_*\Lam_T[i]\) with \(a\colon T\to X\) proper and \(T\) smooth and connected of dimension \(d\), and let \(P'\mid Ra'_*\Lam_{T'}[i']\) be a second generator on a variety \(X'\). For any morphisms \(u\colon X\to W_1\) and \(g\colon W_2\to X\) with base change \(\tilde a\colon T\times_X W_2\to W_2\), proper base change and the K\"unneth formula yield
\begin{align*}
 \DD P &\mid \DD(Ra_*\Lam_T[i])\simeq Ra_*\Lam_T[2d-i],\\
 P\boxtimes P' &\mid R(a\times a')_*\Lam_{T\times T'}[i+i'],\\
 Ru_!P &\mid R(ua)_!\Lam_T[i],\\
 g^*P &\mid g^*Ra_*\Lam_T[i]\simeq R\tilde a_!\Lam_{T\times_X W_2}[i].
\end{align*}
By the claim above, all four right-hand sides lie in \(\mathcal M\), and since \(\mathcal M\) is closed under direct summands, the left-hand sides do as well. Thus \(\mathcal M\) is stable under \(\DD\), \(\boxtimes\), \(Ru_!\), and \(g^*\), and therefore also under \(Ru_*=\DD Ru_!\DD\), \(g^!=\DD g^*\DD\), \(A\otimes B=\Delta^*(A\boxtimes B)\), and \(R\mathcal{H}om(A,B)=\DD(A\otimes\DD B)\).

Because simple perverse sheaves of geometric origin are generated from \(\Lam_{\rm pt}\in\mathcal G_{\rm pt}\) by the six operations and taking simple perverse constituents, every simple perverse sheaf \(P\) of geometric origin on \(X\) lies in \(\mathcal G_X\). Hence there is a proper morphism \(a\colon T\to X\) with \(T\) smooth such that \(P\mid Ra_*\Lam_T[i]\), which gives
\[
 Rf_*P\mid R(fa)_*\Lam_T[i].
\]
By the smooth case, \(R(fa)_*\Lam_T[i]\) is a semisimple complex of geometric origin, and so is \(Rf_*P\). Hence the first statement of Theorem~\ref{appl} follows by additivity. Finally, since semisimple perverse sheaves of geometric origin are stable under open restriction and shifted pullback along projective bundles by \cite[4.2.5--4.2.6.2, 6.2.4]{BBD}, Lemma~\ref{universal} gives \eqref{rhl}.
\end{proof}

\section{Pure complexes over finite fields}\label{arith}

Throughout this section, \(\ell\) is a prime which is invertible in \(\F_q\). We use the ordinary weight bounds of \cite[3.3.1, 6.2.3]{WeilII} and their dual formulation \cite[5.1.8, 5.1.13--5.1.14]{BBD}, and denote the corresponding subcategories of mixed complexes by \(D_{\le w}\) and \(D_{\ge w}\). We omit the subscript \(0\) when passing to geometric objects over \(\overline{\F}_q\). 

Although Sections~\ref{fouriersec}--\ref{images} assume \(k\) algebraically closed, the definitions of \(\cR\), \(\cE_{\chi^{-1}}\), \(\cT_V\), and \(\cL^\chi\), the smoothness of \(r_X\), and the base-change isomorphisms \eqref{openT} and \eqref{propertransform} require only that the ground field contain the \(n\)-th roots of unity and commute with base change; hence they descend to \(\F_q\) whenever \(\mu_n\subset\F_q^\times\).

\begin{lem}\label{lem:weights}
Let $Y_0$ be a projective variety over $\F_q$ equipped with a very ample line bundle $L_0$ and an $N$-dimensional linear system $V_0\subseteq H^0(Y_0,L_0^m)$ whose base change to $\overline{\F}_q$ satisfies the hypothesis of Section~\ref{intro}. Assume that $\F_q$ contains the $n$-th roots of unity, where $n>1$ divides $m$ and $\operatorname{char}(\F_q)\nmid n$. Then for every integer \(w\), the functor \(\cT_{V_0}\) on \(Y_0\) satisfies
\begin{equation}\label{bounds}
 \cT_{V_0}(D_{\le w})\subset D_{\le w+N},\qquad  \cT_{V_0}(D_{\ge w})\subset D_{\ge w+N}.
\end{equation}
\end{lem}
\begin{proof}
We take \(f_0=\mathrm{id}_{Y_0}\) in \eqref{propertransform}, then
\[
 \cT_{V_0}(P_0)\simeq(Rg_{Y_0*}r_{Y_0}^*P_0)_\chi[N].
\]
Since \(r_{Y_0}\) is smooth of relative dimension \(N\), the functor \(r_{Y_0}^*[N]\) raises both weight bounds by \(N\): the upper bound follows from ordinary pullback, and the lower bound from \(r_{Y_0}^!\simeq r_{Y_0}^*[2N](N)\). Because \(g_{Y_0}\) is proper, \(Rg_{Y_0*}\) and taking $\chi$ isotypic component preserve both weight bounds, so \eqref{bounds} holds.
\end{proof}

\begin{proof}[Proof of Theorem~\ref{pure}]
Since proper direct image preserves both weight bounds, we may replace \(K_0\) by \(Rf_{0*}K_0\) and assume that \(f_0\) is the identity on \(S_0\). By Lemma~\ref{lem:locality}, we may further assume that \(S_0\) is affine. We choose an open embedding into a projective variety \(j_0:S_0\hookrightarrow Y_0\) with a very ample line bundle \(L_0\) on \(Y_0\). As before, we denote \(V_0=H^0(Y_0,L_0^m)\) and take \((n,m)=(2,4)\) in odd characteristic and \((n,m)=(3,3)\) in characteristic \(2\). Passing to a finite extension of \(\F_q\) so that \(\F_q\) contains the \(n\)-th roots of unity, Lemma~\ref{lem:weights} applies on \(Y_0\). Such an extension preserves the weight bounds \cite[5.1.10]{BBD} and does not change geometric semisimplicity.

Suppose now that \(K_0\) is pure of weight \(w\). We consider the canonical morphism
\[
 E_0=Rj_{0!}K_0\longrightarrow F_0=Rj_{0*}K_0,
\]
together with \(J_{i,0}=\im(\pH^i E_0\to\pH^i F_0)\). Here \(E_0\in D_{\le w}\) and \(F_0\in D_{\ge w}\). After a further finite extension of \(\F_q\), we can choose a dense open subset \(U_0\subset V_0^\times\) whose base change \(U\subset\Vt\) satisfies Theorem~\ref{main} for all perverse cohomology sheaves of \(E\) and \(F\).

By Proposition~\ref{Tbefore} and Theorem~\ref{main}, the complexes \(\cT_{V_0} E_0\) and \(\cT_{V_0} F_0\) have lisse cohomology on \(U_0\), where perverse exactness of \(\cT_{V_0}\) is checked after geometric base change, which is conservative and \(t\)-exact. Writing \(\Phi_{U_0}(-)=(\cT_{V_0}(-))|_{U_0}[-N]\),
exactness and Lemma~\ref{lem:weights} give the image and the weight
bounds on the corresponding lisse Weil sheaves:
\[
 \Phi_{U_0}(J_{i,0})=\im\Bigl(\underbrace{\cH^{i-N}(\cT_{V_0} E_0)|_{U_0}}_{\text{weights }\le w+i}\longrightarrow\underbrace{\cH^{i-N}(\cT_{V_0} F_0)|_{U_0}}_{\text{weights }\ge w+i}\Bigr).
\]
For the second bound, we use the duality identity \(\cH^{-r-2N}(\DD B)\simeq(\cH^r B)^\vee(N)\) for any complex \(B\) with lisse cohomology on the smooth \(N\)-dimensional variety \(U_0\). The image \(\Phi_{U_0}(J_{i,0})\) is therefore pure of weight \(w+i\).

Since \(U_0\) is smooth, hence normal,
\cite[Theorem~3.4.1(iii)]{WeilII} implies that \(\phiu(J_i)\) is
semisimple, so \(J_i\) is semisimple by Theorem~\ref{main}. Finally,
\[
 j^*J_i=\im(\pH^i K\xrightarrow{\mathrm{id}}\pH^i K)=\pH^i K
\]
is semisimple, because open restriction sends simple perverse sheaves to simple perverse sheaves or zero.

For the second statement, assume that \(f_0\) is projective and \(K_0\) is a pure perverse sheaf. Let \(\mathcal C\) be the class of perverse sheaves on varieties over \(\overline{\F}_q\) that admit a pure model over some finite extension of \(\F_q\). This class is stable under open restriction and shifted pullback along projective bundles. Moreover, any projective morphism \(f'\colon X'\to S'\) over \(\overline{\F}_q\) and a pure model of any \(P\in\mathcal C\) on \(X'\) descend to a common finite extension of \(\F_q\), so \(\pH^0 Rf'_*P\) is semisimple by the first statement. Lemma~\ref{universal} therefore gives the relative hard Lefschetz isomorphisms for \(f\) and \(K\) over \(\overline{\F}_q\). Since base change to \(\overline{\F}_q\) is conservative, \eqref{rhlfq} holds over \(\F_q\). Finally, over \(\overline{\F}_q\) we may trivialize the Tate twist, and Deligne's Lefschetz splitting criterion \cite{Del68,DelSplit}, \cite[Theorem~5.3.1]{dCMsurvey} yields the splitting \(Rf_*K\simeq\bigoplus_i(\pH^i Rf_*K)[-i]\), which is a semisimple complex by the first statement.
\end{proof}

\raggedbottom

\end{document}